\documentclass[11pt,letterpaper]{article}
\usepackage[T1]{fontenc}
\usepackage{lmodern}
\usepackage[margin=1.14in,top=1.05in,bottom=1.1in]{geometry}
\usepackage{amsmath,amsthm,amssymb,booktabs,microtype}
\usepackage{tikz}
\usetikzlibrary{arrows.meta}
\definecolor{ink}{RGB}{24,71,101}
\definecolor{accent}{RGB}{0,104,93}
\usepackage[colorlinks=true,linkcolor=ink,citecolor=ink,urlcolor=ink]{hyperref}
\hypersetup{pdftitle={A lone king against a king and knights on large finite chessboards},pdfauthor={Muxi Li}}
\newtheorem{theorem}{Theorem}[section]
\newtheorem{prop}[theorem]{Proposition}
\newtheorem{cor}[theorem]{Corollary}
\newtheorem{lemma}[theorem]{Lemma}
\theoremstyle{definition}

\newcommand{\Z}{\mathbb Z}
\newcommand{\R}{\mathbb R}
\newcommand{\di}[1]{\lVert #1\rVert_\infty}
\newcommand{\bd}{\partial}
\newcommand{\E}{\mathcal E}
\newcommand{\CC}{\mathcal C}
\newcommand{\pass}{\pi}
\newcommand{\Del}{\Delta}
\newcommand{\eps}{\varepsilon}
\newcommand{\code}[1]{\texttt{\small #1}}
\newcommand{\heading}[1]{\smallskip\noindent\textbf{#1.}\enspace}
\title{\vspace{-1.5em}\LARGE\bfseries A lone king against a king and knights\\ on large finite chessboards}
\author{Muxi Li}
\date{}
\begin{document}
\maketitle
\vspace{-1.8em}
\begin{abstract}
Can a king assisted by a fixed number of knights generally force mate on
arbitrarily large finite chessboards? We prove a uniform negative answer
to this question of John Beasley. For each positive integer \(p\) there is a
constant \(D_p\) such that, on every sufficiently large square board, a lone
king initially farther than \(D_p\) from every opposing piece can avoid mate
against a king and \(p\) knights, with either side to move. This includes
starts on the edge and in a corner. For any placement of the attacking
pieces, only \(O_p(1)\) squares can therefore be winning starts for the
attacker. The proof uses four computer-checked integer potentials to
control interference by the attacking king or by at most two knights.
They bound the number of moves available to the remaining pieces.
A multiscale evasion argument then keeps the defending king in a bounded
region. We also give a quantitative result for a growing number of knights.
\end{abstract}

\section{The problem and the results}\label{sec:intro}

A lone king can try to outrun a group of knights. What can it do when
it runs out of board? Beasley posed two complementary questions about
this obstruction in 1997 \cite[questions 3 and 4]{Beasley}.
For every fixed number of knights, is there a board on which they and
their king cannot generally force mate, or does some fixed number suffice
on boards of all sizes? He specifically wished to exclude exceptional draws
caused by an immediate stalemate. He also suggested a strategy for
the defender, namely to travel from one sparsely occupied region to
another \cite{Beasley,BeasleyAgain}.

We work on \(Q_n=\{0,\ldots,n-1\}^2\). White has a king \(K\) and \(p\)
knights \(N_1,\ldots,N_p\), and Black has a king \(k\). The letters also
denote the squares occupied by the pieces. A king steps to one of its
eight neighbours and a knight jumps by a signed permutation of \((1,2)\).
The players alternate, moving one piece per turn. Black can capture an
undefended knight. Kings cannot be adjacent, and a king may not move
into check. We use static legality, with distinct occupied squares and
Black out of check when White is to move. We impose no reachability
condition from an opening array. White wins by checkmate. Stalemate
and infinite play are draws, and there is no move-count rule. Distances
in the next theorem are Chebyshev distances.

\begin{theorem}[Uniform escape]\label{thm:main}
For every integer \(p\ge1\) there are integers \(D_p,n_p\) such that on every
\(Q_n\) with \(n\ge n_p\), Black can avoid checkmate whenever
\[
    \min_{W\in\{K,N_1,\ldots,N_p\}}\di{k-W}>D_p .
\]
Either side may move first. There is no restriction on the placement
or subsequent coordination of the white pieces beyond the stated hypotheses.
\end{theorem}

For a fixed placement of White and a specified side to move, let
\(w_n\) be the number of legal choices of \(k\) from which White can force
mate, and \(b_n\) the number of legal choices. For \(n\ge n_p\) the theorem gives
\begin{equation}\label{eq:density}
 w_n\le (p+1)(2D_p+1)^2,\qquad b_n\ge n^2-9(p+1).
\end{equation}
Indeed, each white piece excludes at most its own square and eight
attacked squares. Thus \(w_n/b_n=O_p(n^{-2})\) uniformly in the placement
of White. This gives a quantitative interpretation of Beasley's expression
\emph{in general} and answers his third question affirmatively and his
fourth negatively.

The order of the uniform bound is sharp for \(p\ge2\) with White to move.
For example, put \(k\) on a1, \(K\) on c2 and knights on c3 and d4.
The move d4--b3 mates, since c3 covers a2 and c2 covers b1 and b2.
For any fixed \(p>2\) the additional knights can start far away.
Thus the maximum of \(w_n/b_n\) over white placements is
\(\Theta_p(n^{-2})\) in this case.

For three knights, Kot\v{e}\v{s}ovec conjectured that the ending
eventually ceases to be a general win \cite{OEIS}. We give an explicit
family of draws for every \(n\ge10^{73}\), even with all four white
pieces in a \(2\times2\) square and the black king near the centre.
This very large sufficient bound does not locate the transition.
There is also a distinction between a general win and the existence of
a mate. If the longest mate is defined by maximizing over just the winning
positions, the preceding example shows why this maximum remains defined
on arbitrarily large boards.

The constants also allow the material to grow. All logarithms are natural.
\begin{cor}\label{cor:growing}
Fix \(0<\eta<1\). Uniformly for positive integers \(p=p(n)\) satisfying
\[
                p^3\le 6(1-\eta)\frac{\log n}{\log\log n},
\]
the proportion \(w_n/b_n\) is at most \(n^{-2\eta+o(1)}\) as \(n\to\infty\).
\end{cor}

\heading{Proof outline}
We associate a point to each group consisting of the white king and a
knight, and to each triple of knights. Far from these points Black can
face at most the king alone or two knights locally. A single knight can
nevertheless interfere for a long time. The key is to charge the
attacker for the moves needed to keep the local pieces near Black.
This gives a strict speed advantage over the associated points when
time is measured in completed runs, even if a run takes many moves.
Sections~\ref{sec:geometry}--\ref{sec:run} establish this reduction.

Our treatment of the resulting pursuit problem draws on the recursive
grid strategies of Nisse and Suchan \cite{NS} and Fomin et al.\ \cite{FGKNS}.
In our setting the prescribed displacements have errors, a pursuer may
respond after the direction is chosen, and the time spent on a run can
be unbounded. Section~\ref{sec:evade} gives a self-contained argument in
the required norm. Section~\ref{sec:board} puts the runs on a finite board
and removes the initial clearance from the boundary. The only exhaustive
computations in the proof are the local checks in Section~\ref{sec:cert}.
Appendix~\ref{app:verify} specifies how to reproduce them.

\section{Groups of pieces and directions of travel}\label{sec:geometry}
Use the octagonal norm
\[
 g(x,y)=\max\{|x|,|y|\}+\tfrac12\min\{|x|,|y|\}
       =\tfrac12\bigl(\|(x,y)\|_\infty+\|(x,y)\|_1\bigr).
\]
Its unit ball has vertex set
\[
 \E=\{(\pm1,0),(0,\pm1),(\pm2/3,\pm2/3)\},
\]
with independent signs. A king move has length at most \(3/2\) and
a knight move has length \(5/2\). Label the knights and form the points
\begin{equation}\label{eq:centres}
 C_i=\tfrac58K+\tfrac38N_i,\qquad
 M_{ij\ell}=\tfrac13(N_i+N_j+N_\ell)\quad(i<j<\ell).
\end{equation}
Write \(\CC\) for this indexed family of \(m=p+\binom p3\) points.
The largest possible contributions of \(K\) and \(N_i\) to the
displacement of \(C_i\) in one move coincide, since \((5/8)(3/2)=(3/8)(5/2)=15/16\).
The corresponding bound for \(M_{ij\ell}\) is \(5/6\).
These estimates use the rule that only one piece moves.

If a square of Chebyshev radius \(a\) about \(k\) contains \(K\) and a
knight or three knights, it contains one of the points in
\eqref{eq:centres} by convexity. Consequently, if all the points have
\(g\)-distance greater than \(3a/2\) from \(k\), the white pieces in the
square consist of \(K\) alone, at most two knights, or none.
After a capture this observation uses only groups with all members
still present.

A \emph{round} starts just before Black moves and ends after White's
reply. Black may be in check at the beginning of a round. For a sequence
of rounds in one strip let \((X,Y)\) be Black's net displacement and
put \(S=X+Y\). Up to symmetries of the board there are two directions.
Use the following signed, additive progress \(A\).
\[
\begin{array}{c@{\qquad}cc}
 & u & A\\ \hline
 \text{north} &(0,1)&Y\\
 \text{north-east}&(2/3,2/3)&3S/4
\end{array}
\]
The strips below bound the range of the transverse coordinate \(x_k\)
by 27 in the first case and that of \(x_k-y_k\) by 22 in the second.
For any subinterval in a fixed strip,
\begin{equation}\label{eq:residual}
     g((X,Y)-Au)\le 50,\qquad g(X,Y)\le |A|+50 .
\end{equation}
The first residual is \((X,0)\) or
\(\tfrac12(X-Y,Y-X)\), respectively. A single round changes \(A\)
by at most \(3/2\) in absolute value.

\section{Four local certificates}\label{sec:cert}
For the moment play on \(\Z^2\). Black must stay in a specified strip.
All offset radii are Chebyshev radii. Only the selected white pieces are present, and they may leave the strip.
White can also pass, representing a move by a piece outside the selected
group. This enlarges the set of replies available to White. Write \(T\)
for the number of complete rounds and \(P\) for the number of passes in
an interval. Let \(\pass\) be the one-round pass indicator.

Each certificate gives a nonnegative integer potential \(V\) on
states immediately before Black moves. Its assertion has the following
form. For each state \(s\) in its domain there exists a legal black move
\(b\) such that
\begin{equation}\label{eq:bellman}
 c(s,b,w)+V(s')\le V(s)\qquad\text{for every white reply }w .
\end{equation}
Here \(s'\) is the next state. An explicitly permitted capture may
terminate a two-knight test. All one-round inequalities that apply to
the same state must hold for the \emph{same} black move. In particular a
strategy chosen this way works without being told the length of the
interval on which it will be used.

\subsection{The white king alone}
Let \((i,j)=K-k\). In the axial strip the transverse coordinate relative
to the start is \(z\in[-10,10]\). In the diagonal strip it is the change
in \(x_k-y_k\), with \(z\in[-11,11]\). The axial and diagonal bounds are
\begin{align}
 10P+10\Del j+\Del V &\le 3Y,          &0\le V&\le20, \label{eq:ka}\\
 4P+2\Del(i+j)+\Del V &\le S,           &0\le V&\le13. \label{eq:kd}
\end{align}
Here and below \(\Del\) means final minus initial value. These inequalities
follow by summing the one-round tests, using \(P=\pass\) for one round.

Both potentials vanish for \(\di{(i,j)}>7\). The finite tests cover all
relative positions of radius at most 9 with nonadjacent kings, at
every strip coordinate. Outside this box Black moves straight north or
north-east, respectively. The relative position changes by at most two
in each coordinate over a round, so both potentials stay zero. In
\eqref{eq:ka} a pass gives \(\Del j=-1\) and a king move gives
\(\Del j\le0\). In \eqref{eq:kd} the corresponding bounds on
\(\Del(i+j)\) are \(-2\) and 0. Thus the straight move satisfies the
required inequality in each exterior case.

\subsection{Two knights in an axial strip}\label{sec:ax}
Let \(a,b\) be the offsets of the two knights from \(k\), and set
\(Q=a_y+b_y\). The strip coordinate is \(z=13+x_k-x_{k,0}\in[0,27]\),
where \(x_{k,0}\) is the starting file. We exclude four states. They have
\[
 (z,d)\in\{(0,-1),(27,1)\},\qquad
 \{a,b\}=\{(d,t),(d,t+1)\},\qquad t\in\{-1,0\}.
\]
Assign them potential \(+\infty\). On every other state the potential
lies in \([0,40]\). Black can capture a knight legally or choose a move
such that, for all replies, the next state has finite potential and
the following inequality holds for one round. Summing it over any
interval without a capture gives
\begin{equation}\label{eq:na}
                T+4P+2\Del Q+\Del V\le 2Y.
\end{equation}
The initial file 13 excludes all four exceptions. The one-round
assertion prevents entry into them.

The finite computation covers all unordered pairs of distinct nonzero
offsets of radius at most 19. The potential vanishes when either
radius exceeds 16. If one radius exceeds 19, it will still exceed 16
after any round. This distant knight cannot attack a candidate square.
Even at a strip boundary at least two adjacent squares one rank north
are available geometrically. They have opposite colours, whereas all
squares attacked by a single knight have the same colour. Black can
therefore advance one rank, capturing if necessary. In the absence of
a capture, a pass gives \(\Del Q=-2\), and a jump gives
\(\Del Q\le 2-2=0\). In both cases \eqref{eq:na} holds. With one or zero
knights left, the same colour argument guarantees one rank per round.

\subsection{Up to two knights in a diagonal strip}\label{sec:dg}
Here \(z=7+(x_k-y_k)-(x_{k,0}-y_{k,0})\in[0,14]\).
For a black step of coordinate sum \(s\), put \(d=0\) for a white pass
and \(d=3-j_x-j_y\) for a knight jump \(j\). In particular \(d\ge0\).
The diagonal certificate gives \(0\le V\le1176\) and
\begin{equation}\label{eq:raw}
                     151-143s-50d+V'\le V .
\end{equation}
If at most one knight remains, or one of the two has radius greater
than 13, the move can be chosen from east, north and north-east so that
also
\begin{equation}\label{eq:fast}
                V\le24,\qquad 8(4-3s)+V'\le V.
\end{equation}
A captured knight disappears immediately. The surviving knight may
jump on that same white turn. Summing \eqref{eq:fast} over any sequence
of such rounds gives \(T\le A+3/4\), since \(32T-24S\le24\).

On intervals with two knights and no capture let
\(Q=a_x+a_y+b_x+b_y\). Then \(\sum d=3(T-P)-\Del Q-2S\), because
the two offsets both change when Black moves. Thus \eqref{eq:raw} gives
\begin{equation}\label{eq:nd}
                  T+150P+50\Del Q+\Del V\le43S .
\end{equation}

The potential for no knight is zero. The singleton table is supported
in radius 6, with maximum 24. The pair potential is the larger of the
singleton values except for listed corrections with both radii at most
10. The finite test covers radii through 13, including zero and one
knight, and enforces both inequalities for the latter cases. If a
knight has radius greater than 13, delete it for this choice of move.
It cannot attack the destination and its radius will still exceed 10
after the reply. The potential values before and after the round in
\eqref{eq:raw} and \eqref{eq:fast} are thus unchanged by the deletion. A jump by the deleted knight
corresponds to a pass in the smaller game, with a nonnegative discount
\(50d\) in the full game. These observations also apply when the nearer
knight is captured. This proves the exterior assertion, even if the
identity of the more distant knight changes between rounds.

\subsection{Size of the finite checks}
The counts in Table~\ref{tab:cert} include all transverse coordinates.
For example, the axial two-knight count is
\(28\binom{39^2-1}{2}-4\). The diagonal count is
\(15(1+728+\binom{728}{2})\). The two king counts are
\(21(19^2-9)\) and \(23(19^2-9)\).
\begin{table}[htbp]
\centering
\small
\begin{tabular}{@{}lrrrr@{}}
\toprule
Local pieces and direction & Strip levels & Test radius & States tested & Max.\ finite \(V\)\\
\midrule
King, north &21&9&7,392&20\\
King, north-east &23&9&8,096&13\\
Two knights, north &28&19&32,324,316&40\\
Up to two knights, north-east &15&13&3,980,355&1,176\\
\bottomrule
\end{tabular}
\caption{Domains checked for the one-round inequalities. The arguments
outside these domains do not impose a bound on the board size.}\label{tab:cert}
\end{table}

\section{A run in a prescribed direction}\label{sec:run}

We now use the certificates to control every point of \(\CC\) over a
whole run. The constants below are chosen to separate the estimates.
Set
\begin{equation}\label{eq:fixed}
 H=10^9,\qquad a_0=10^4H,\qquad R=10^5H,\qquad
 v=\frac{999}{1000},\qquad \eps_0=10^{-5}.
\end{equation}
Write \(d_\bd(x)=\min(x_1,x_2,n-1-x_1,n-1-x_2)\) for the distance to
the edge. We call a point of \(\CC\) active if all its pieces survive.
Inactive points retain fixed coordinates as specified below.

\begin{prop}[One run]\label{prop:run}
Suppose it is Black's turn, \(d_\bd(k)\ge2H\), and \(g(k-C)\ge R\) for
each active point \(C\). For each \(u\in\E\) there is a strategy for Black
such that against every legal sequence of replies the run either ends
in a draw, continues indefinitely with legal moves, or completes
after a positive number of rounds with
\begin{equation}\label{eq:step}
        g(k'-k-Hu)\le\eps_0 H,\qquad
        g(C'-C)\le vH\quad(C\in\CC).
\end{equation}
Throughout the run Black stays within \(g\)-distance \(H+1000\) of
the starting square. A point that becomes inactive during a completed
run is assigned its starting coordinates for that run and keeps them
from then on.
\end{prop}

\begin{proof}
Select the white pieces within Chebyshev distance \(a_0\) of \(k\).
Since \(3a_0/2<R\), they are a king alone or at most two knights.
Fix these labels for the entire run. The other pieces are called
external. Begin the appropriate strip at its prescribed starting
coordinate, rotating or reflecting the axes to match \(u\).
Stop at the first round end with \(A\ge H\). If play ends in a draw
earlier, Black has already succeeded.

Initially we analyse the local play with external moves represented
by passes. After a capture, keep the same strip and use the rule for
the remaining number of knights. No external piece joins the local
group. We will show from prefix bounds that the local choices are
always legal on the board.

\heading{Intervals between contacts}
Take a sample at the start of the run and after each white reply,
including the reply that completes the run. A sample is a \emph{contact}
if the selected king is within Chebyshev distance 20 of Black, or if
both selected knights are present and both are within that distance.
There is no contact when the local group has fewer than two knights
and no king.

At each contact Black uses a certified move. At every other sample
Black uses the forward or accelerated rule specified below, even if
contact will later be restored. Thus each decision uses only the current
state. In an interval between any two contacts the selected
pieces at its endpoints are the same. In particular there was no capture.
They may have moved far away and back in the meantime.

Each component of a relative position changes by at most 40 between
the two contacts. Substitution into
\eqref{eq:ka}, \eqref{eq:kd}, \eqref{eq:na} and \eqref{eq:nd} gives
\begin{equation}\label{eq:four}
\begin{array}{ll}
 K,\ \text{north}       &10P\le3A+420,\\
 K,\ \text{north-east}  &4P\le4A/3+173,\\
 NN,\ \text{north}      &T+4P\le2A+200,\\
 NN,\ \text{north-east} &T+150P\le(172/3)A+9176 .
\end{array}
\end{equation}
For instance, the last error term is \(50\cdot160+1176\).
Since \(T\ge A\) in the axial case, the four rows imply
\begin{equation}\label{eq:pass}
              A\ge-200,\qquad P\le 0.39 A+200.
\end{equation}
Indeed the respective slopes for \(P\) are \(3/10,1/3,1/4,86/225\).
For negative \(A\) the intercepts alone are at most 62, while
\(0.39A+200\ge122\). In both two-knight cases we also have
\begin{equation}\label{eq:duration}
                  T\le60\max(A,0)+10000 .
\end{equation}

By \eqref{eq:residual} the \(g\)-displacement of each selected piece
is at most \(|A|+50+60\le A+510\). For any point \(C\) that survives
the interval, let \(w\) be the total weight of its selected pieces
in \eqref{eq:centres}. If \(C=C_i\), then \(w\le5/8\) and each external
move contributes at most \(b=15/16\). If \(C=M_{ij\ell}\), then \(w\le2/3\)
and \(b=5/6\). The external pieces have only \(P\) moves in all. Hence
\[
             g(\Del C)\le w(A+510)+bP.
\]
The largest possible coefficients of \(A\) after using \eqref{eq:pass} are
\[
 \tfrac58+\tfrac{15}{16}\cdot0.39=0.990625,\qquad
 \tfrac23+\tfrac56\cdot0.39=\tfrac{119}{120}.
\]
Both are below \(0.992\). As \(A\ge-200\), absorbing the intercepts
and the possible loss for negative \(A\) yields
\begin{equation}\label{eq:slow}
                         g(\Del C)\le0.992 A+1000 .
\end{equation}
Tracking passes is what makes both coefficients less than one. Bounding the duration alone would not
give the required displacement estimate.

\heading{All prefixes}
Take any prefix of \(t\) complete rounds, numbered \(0,\ldots,t-1\),
with samples at \(0,\ldots,t\). If there are contacts, take the first
and last, at \(i\) and \(j\), and apply the preceding estimates to
\([i,j)\), possibly empty. Set aside round \(j\) if \(j<t\).
Also set aside the first round in which a knight is captured, if
there is one, counting a repeated exception only once. If there are
no contacts, use only the capture exception. These choices are for
analysis and require no foresight in the strategy.

The remaining rounds form at most four intervals. Each such round
begins out of contact. The following rules apply at every non-contact
sample, including those inside \([i,j)\).
Against a distant king, move straight ahead. Against two knights
with at least one farther than 20, use the forward rule of
Section~\ref{sec:ax} or the simultaneous inequalities of
Section~\ref{sec:dg}. These choices satisfy the ordinary certificate
even if contact is later restored. With one or zero knights use the
same forward or accelerated rule. A second capture is covered by the
one-knight rule, including \eqref{eq:fast} in the diagonal case.
Each remaining interval therefore has
\[
                  A\ge0,\qquad T\le A+1 .
\]
Every surviving point moves by at most \((15/16)(A+1)\) on this
interval. Each exceptional round has progress at least \(-3/2\) and
moves a surviving point by at most \(15/16\). Adding to
\eqref{eq:slow} proves, for the full prefix,
\begin{equation}\label{eq:prefix}
               A\ge-210,\qquad g(\Del C)\le0.992 A+2000 .
\end{equation}
Indeed the extra cost beyond \(0.992 A\) is less than 3 per exception
and at most 1 per remaining interval. The point in this estimate is
any one still active at the prefix end.

\heading{Duration and legality}
Before and at the stopping time, \(A\le H+2\). Write \(A=\alpha+\beta+\gamma\)
for the progress between contacts, in the remaining intervals and in
the exceptional rounds, respectively, using zero for absent parts.
Then \(\alpha\ge-200\), \(\beta\ge0\), \(|\gamma|\le3\), so
\(\alpha\le H+5\) and \(\beta\le H+205\). With knights or no local pieces
the number of rounds is at most
\[
             60(H+5)+10000+(H+205)+4+2<100H+20000 .
\]
With the king alone the number of \emph{external moves} is at most
\[
             0.39(H+5)+200+(H+205)+4+2<2H+20000 .
\]
This second estimate allows Black to be delayed by arbitrarily many
moves of the white king.

We now induct on the length of an actual prefix. By
\eqref{eq:residual} and \eqref{eq:prefix}, Black is within \(H+1000\)
of its initial square in \(g\), hence also in Chebyshev distance.
Each external piece has moved at most \(100H+20000\) times.
Thus its current Chebyshev distance from Black exceeds
\[
            a_0-2(100H+20000)-(H+1000)>3 .
\]
It can neither occupy nor attack the next king destination. The
initial clearance \(2H\) keeps that step on the board. Every actual
white reply now projects to an allowed local reply or pass, so all
the prefix estimates continue to apply. The bound before the next
black step uses only the prefix already played. This proves legality
even when White checks on the last move of that prefix.

If the run continues indefinitely, Black has a legal move at every
turn. Otherwise at completion \(H\le A\le H+2\). The error in the
prescribed displacement is at most \(50+2\le\eps_0 H\), and
\(0.992(H+2)+2000<vH\). For a group losing a knight, assign its
point the previous run-boundary value, giving displacement zero.
This assignment is made at the end of the run and never enters the
choice of moves within it. Every surviving group still has its actual
coordinates. This proves \eqref{eq:step}.
\end{proof}

\section{Avoiding finitely many slower points in a bounded region}\label{sec:evade}

We give the geometric argument separately. A step in this section
will correspond to an entire run in the chess game. The ability to
keep the evader near its starting point is essential on a finite board.

\begin{lemma}\label{lem:evade}
Let \(m\ge1\), \(H,R>0\), \(0\le v<1\), \(\delta=1-v\) and
\(0\le\eps_0\le\delta/8\). An evader at \(x\in\R^2\) chooses a direction
\(u\in\E\) at each step. For the evader and \(m\) pursuing points \(C_i\)
the outcome satisfies
\[
 g(x'-x-Hu)\le\eps_0H,\qquad g(C'_i-C_i)\le vH.
\]
The outcome can depend on the entire history, including the direction
just chosen. Set
\begin{align*}
 B&=\left\lceil\max\{64/\delta,R/H,1\}\right\rceil,\qquad
 J=\lceil720/\delta\rceil,\\
 q&=\lceil16mJB/\delta\rceil,\qquad h_j=q^jH\quad(0\le j\le m).
\end{align*}
If \(x_0=O\) and all initial distances \(g(x_0-C_i)\) are at least
\(h_m\), the evader can ensure at every step endpoint that
\[
              g(x-O)\le5h_m,\qquad \min_i g(x-C_i)\ge R .
\]
\end{lemma}

\begin{proof}
Call the given steps elementary. Define
\[
 r_i=8Bh_{i-1}\quad(1\le i\le m),\qquad
 \eps_j=\eps_0+2jJB/q\le\delta/4 .
\]
A level \(j\) step consists of exactly \(q^j\) elementary steps. We prove
inductively that if \(g(x-C_i)\ge r_i\) for \(i\le j\), then for each
\(u\in\E\) a level \(j\) step can achieve the following three conditions.
\begin{enumerate}
\item Its displacement differs from \(h_j u\) by at most \(\eps_jh_j\)
in the norm \(g\).
\item Each \(i\le j\) ends at distance at least \(r_i\) from the evader
and stays at distance at least \(R\) at every elementary endpoint.
\item No initial condition is needed for \(i>j\). Every pursuing point
moves by at most \(vh_j\) over the step.
\end{enumerate}
The last bound follows from the number of elementary steps. The claim
at \(j=0\) is the hypothesis on a single elementary step.

Assume the claim at \(j<m\). Write \(h=h_j\), \(C=C_{j+1}\) and
\(r=8Bh\). In the next \(q\) level \(j\) steps the first \(j\) points
are handled by induction, whatever directions we choose. Over any
\(a\) such steps, including all intermediate elementary endpoints, the
change of the relative vector \(x-C\) from its starting value is at most
\begin{equation}\label{eq:drift}
                   (1+\eps_0+v)ah\le2ah .
\end{equation}

\heading{Approach}
Use the prescribed direction \(u\) while the current distance from \(C\)
is at least \(r+3h\). By \eqref{eq:drift} each such step is safe and
ends at distance at least \(r\). If this uses all \(q\) steps we are
done. Otherwise the distance at the first interruption belongs to
\([r,r+3h)\).

\heading{Short remainder}
If fewer than \(JB\) steps remain, use each remaining step to move
away from \(C\). More precisely, at the start of each step take a
linear functional \(\ell\) supporting \(g\) at \(z=x-C\), so
\(\ell(z)=g(z)\) and \(\ell(y)\le g(y)\) for all \(y\).
Such a functional exists since \(g\) is the maximum of the eight signed
coordinate permutations of \(y_1+y_2/2\). Choose \(w\in\E\) with
\(\ell(w)=1\), possible since the unit ball is the convex hull of \(\E\).
The distance increases by at least \((1-v-\eps_j)h>0\) at each endpoint.
Intermediate distances are at least \(r-2h\ge R\).

\heading{Detour}
If at least \(JB\) steps remain, we use that many steps to get ahead
of \(C\) in direction \(u\). The following polygonal path is planned in
\emph{relative} coordinates. From the present \(z_0=x-C\), extend the
ray through \(z_0\) to radius \(11Bh\). Follow the boundary of that
octagon to \(11Bh\,u\), without traversing an edge twice. The radial
part has length at most \(3Bh\), and the eight sides have length at most
\(22Bh\) each. The path stays at radius at least \(r\) and has length at
most \(179Bh\). Divide it by arc length into \(J\) equal parts, with
endpoints \(z_0,\ldots,z_J\). Then
\begin{equation}\label{eq:waypoints}
       z_J=11Bh\,u,\qquad
       g(z_{a+1}-z_a)\le(\delta/4)Bh .
\end{equation}

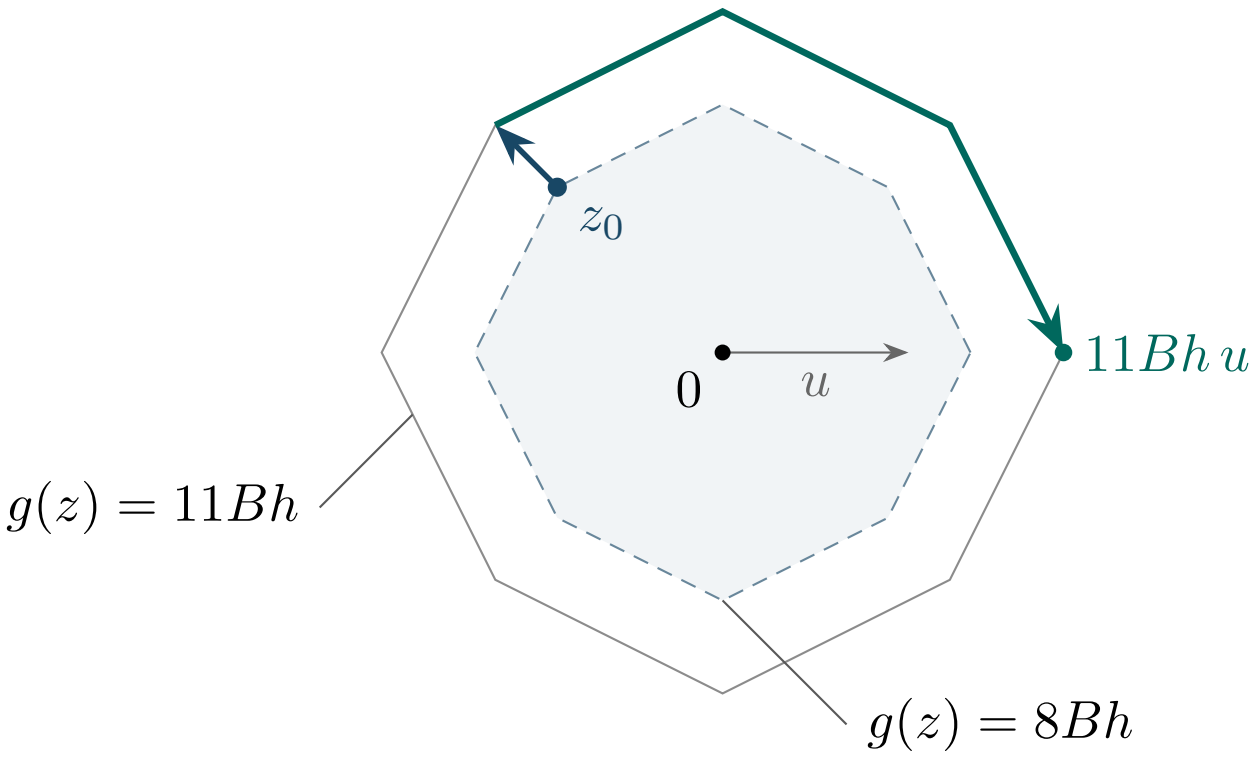
\begin{figure}[htbp]
\centering
\begin{tikzpicture}[x=0.205cm,y=0.205cm,>=Stealth, font=\small]
\def\oct{(1,0)--(0.666667,0.666667)--(0,1)--(-0.666667,0.666667)--(-1,0)--(-0.666667,-0.666667)--(0,-1)--(0.666667,-0.666667)--cycle}
\begin{scope}[scale=8]\fill[ink!6] \oct; \draw[ink!65,densely dashed] \oct;\end{scope}
\begin{scope}[scale=11]\draw[black!45] \oct;\end{scope}
\draw[->,thin,black!60] (0,0)--(6,0) node[midway,below] {\(u\)};
\fill (0,0) circle (1.5pt) node[below left] {\(0\)};
\draw[->,ink,line width=1.05pt] (-5.333333,5.333333)--(-7.3333,7.3333);
\draw[->,accent,line width=1.25pt] (-7.3333,7.3333)--(0,11)--(7.3333,7.3333)--(11,0);
\fill[ink] (-5.333333,5.333333) circle(1.8pt) node[below right] {\(z_0\)};
\fill[accent] (11,0) circle(1.65pt) node[right] {\(11Bh\,u\)};
\draw[black!65] (0,-8)--(4,-12) node[right,black] {\(g(z)=8Bh\)};
\draw[black!65] (-10,-2)--(-13,-5) node[left,black] {\(g(z)=11Bh\)};
\end{tikzpicture}
\caption{The reference path for a detour, drawn for an axial target.
The origin represents the current pursuer. Only the reference path is
constrained to stay outside the dashed octagon. The error estimate
guarantees a smaller safe radius for the actual relative positions.}
\label{fig:detour}
\end{figure}

Use \(B\) level \(j\) steps for each part of the path. Put
\(e=\eps_j+8/B\le3\delta/8\). At the start of batch \(a\) maintain
\begin{equation}\label{eq:track}
                  g(x-C-z_a)\le (v+e)Bh .
\end{equation}
This is exact at the start of the first batch. For the current values
of \(C,x\), plan displacement \(D=C+z_{a+1}-x\). By
\eqref{eq:waypoints} and \eqref{eq:track},
\[
            g(D)\le (v+e+\delta/4)Bh<Bh .
\]
Write \(D/(Bh)\) as a convex combination of the eight vertices of the
unit ball. Multiply the weights by \(B\), round down and distribute
the remaining units to distinct entries with largest fractional parts.
Each weight changes by at most one unit after scaling. The resulting
\(B\) directions, in any fixed order, have nominal displacements
summing to within \(8h\) of \(D\). The level \(j\) error adds at most
\(B\eps_jh\). Thus the endpoint is within \(eBh\) of the planned target
using the \emph{initial} position of \(C\) in the batch. The motion of
\(C\) adds at most \(vBh\), giving \eqref{eq:track} for the next batch.
Within the batch, \eqref{eq:drift} gives distance at least
\[
               r-(v+e)Bh-2Bh\ge5Bh\ge R .
\]

At the last batch endpoint take a supporting functional \(\ell_u\) with
\(\ell_u(u)=1\). Since \(v+e<1\),
\[
                  \ell_u(x-C)\ge(11-v-e)Bh>10Bh .
\]
Resume direction \(u\) for the remaining steps. This projection
increases by at least \((1-v-\eps_j)h\) per step. The final distance
exceeds \(r\), and \eqref{eq:drift} gives safety in between.

\heading{Error and confinement}
In either case at most \(JB\) directions were changed. Each change costs
at most \(2h\) relative to the prescribed displacement. The total error
is at most \(q\eps_j h+2JBh=\eps_{j+1}h_{j+1}\). This proves the claim
at level \(j+1\).

Since \(q\ge8B\), initially \(h_m\ge r_i\) for every \(i\). Concatenate
level \(m\) steps. At each such step choose an axial direction towards
\(O\) along a coordinate of largest absolute difference, breaking ties
arbitrarily. At \(O\) choose any axial direction. If that difference is at least \(h_m\), the nominal move
decreases the \(\ell_1\) distance by \(h_m\) without increasing the
\(\ell_\infty\) distance. The actual \(g\)-distance thus decreases by
at least \(h_m/2-\eps_m h_m\ge h_m/4\). Otherwise the initial distance
is less than \(3h_m/2\), so the final distance is below \(3h_m\).
All level \(m\) endpoints stay within \(3h_m\) of \(O\). Up to any
intermediate elementary endpoint the evader moves by at most
\((1+\eps_0)h_m\) from the start of that level \(m\) step. This proves
both asserted bounds.
\end{proof}

\section{Escape on the finite board}\label{sec:board}
Return to \eqref{eq:fixed}. With \(m=p+\binom p3\), the parameters
of Lemma~\ref{lem:evade} are
\begin{equation}\label{eq:L}
 B=10^5,\qquad J=720000,\qquad
 q=16mJB\cdot1000,\qquad L_p=h_m=10^9q^m .
\end{equation}
In particular \(\eps_0\le(1-v)/8\).

\begin{prop}[Interior starting positions]\label{prop:inside}
Let \(L=L_p\). If \(d_\bd(k)>6L\) and
\(g(k-C)\ge L+1\) for each point in \eqref{eq:centres}, then Black can
avoid mate, with either side to move.
\end{prop}
\begin{proof}
If White starts, allow its first move. No point moves by more than
\(15/16\), so all initial distances at Black's turn are at least \(L\).
Use \(O=k\) at this time. Interpret an elementary step as the run of
Proposition~\ref{prop:run}, using the full indexed family of \(m\)
points with inactive points frozen.

To justify the availability of every run without assuming the desired
safety, extend the system as follows. If a run is requested when its
hypotheses fail, use the exact displacement \(Hu\) with stationary
points from then on. If a real run yields a permanent draw, the proof
is complete and the same artificial continuation can be used for the
geometric argument. Every completed step in the extended system satisfies
the bounds of Lemma~\ref{lem:evade}. At every step boundary all points
are therefore at distance at least \(R\), and \(g(k-O)\le5L\).
Before any first invalid request we consequently have
\(d_\bd(k)>L>2H\), so the request is valid after all. This excludes
a first such request. Each completed run contains at least one black
move. Thus infinitely many completed runs give infinite legal play,
and an infinite run is itself sufficient.
\end{proof}

\begin{cor}[Three knights]\label{cor:three}
For \(p=3\) and \(n\ge10^{73}\), put the four white pieces in any order
on the \(2\times2\) square with lower left corner \((0,0)\) or
\((\lfloor n/4\rfloor,\lfloor n/4\rfloor)\). Black draws from
\((\lfloor(n-1)/2\rfloor,\lfloor(n-1)/2\rfloor)\), with either side
to move.
\end{cor}
\begin{proof}
Here \(m=4\), \(q=4\,608\,000\,000\,000\,000\), and
\[
             L_3=4.50868486864896\cdot10^{71},
             \qquad 20L_3+1<10^{73}.
\]
The black king has edge clearance at least \(n/2-1\).
Each point lies in the convex hull of White's squares, hence is at
Chebyshev distance at least \(n/4-2\) from Black. The two conditions
of Proposition~\ref{prop:inside} follow.
\end{proof}

\subsection{Starting on the edge or in a corner}
A defender far from all actual pieces can still be close to their
weighted averages. The following entry argument handles that problem
at the same time as proximity to the edge.

\begin{proof}[Proof of Theorem~\ref{thm:main}]
For \(L=L_p\) take
\begin{equation}\label{eq:entry}
       T_0=6L+2+m(4L+4),\qquad D_p=3T_0+10,\qquad n_p=4T_0+10 .
\end{equation}
Allow an initial white move if necessary. For each coordinate choose
a sign pointing towards the middle of the board from \(k\), making
either choice at a tie. Black walks on the resulting fixed diagonal
for up to \(T_0\) rounds. The initial white move costs at most two
units of separation in Chebyshev distance. Each round costs at most
three more, even if the same white piece always moves. Thus all these
steps are safe, with no captures. The sign in each coordinate stays
fixed even if that coordinate crosses the middle.

At the samples after \(t=6L+1,\ldots,T_0\) rounds the edge clearance
exceeds \(6L\). In each coordinate the edge behind Black is at distance
at least \(t\), and the opposite edge at distance at least
\((n-1)/2-T_0>6L\).
Take a supporting functional \(\ell\) in the chosen diagonal direction,
for instance \(\ell(x,y)=x+y/2\) for north-east.
Every round increases \(\ell(k-C)\) for every point by at least
\(3/2-15/16=9/16\). The samples with \(g(k-C)<L+1\) satisfy
\(|\ell(k-C)|<L+1\), so there are at most
\[
                1+\frac{32(L+1)}9\le4L+4
\]
such samples for a given point. There are \(m(4L+4)+2\) samples
available. At least one is good for all points at once.
Black changes strategy at the first such sample and applies
Proposition~\ref{prop:inside}.
\end{proof}

\begin{proof}[Proof of Corollary~\ref{cor:growing}]
Put \(X=\log n\) and \(Q_*=16JB\cdot1000\), so \(q=Q_*m\).
The hypothesis gives, uniformly,
\[
 m=\frac{p^3}{6}+O(p^2+p)
    \le(1-\eta+o(1))\frac{X}{\log X}.
\]
Since \(\log(Q_*m)\le\log X+O(1)\), we obtain
\(\log L_p=\log(10^9)+m\log(Q_*m)\le(1-\eta+o(1))X\).
Both \(n_p\) and \(D_p\) are \(O(mL_p)\), with absolute implied
constants. In particular \(n\ge n_p\) for sufficiently large \(n\).
Substitution into \eqref{eq:density}, using \(p=n^{o(1)}\), proves
the bound.
\end{proof}

\section{Further questions}
The bounds separate the local chess problem from the cost of avoiding
many moving points. The latter cost is particularly large because
we use a separate scale for each triple of knights, even though most
of the triples share pieces. Can one exploit these dependencies?
A different question is to find the first board sizes on which natural
compact attacking formations fail to win. The argument here implies
eventual failure without assuming that success is monotone in board size.
It gives no test for whether a failure observed at one size persists
at the next.

\appendix
\section{Reproducing the local proofs}\label{app:verify}

The ancillary files contain the four integer tables, direct checkers,
a second implementation and generators. Run \code{bash verify.sh}
in their directory, or \code{bash rebuild.sh} to regenerate the tables
and then verify them. Both use Python~3.10 or later, a C++17 compiler
and standard shell utilities. No endgame database or large-board
computation is needed. All comparisons involving the potentials are
integer comparisons. The geometric arguments and the passage to
arbitrary \(p\) are mathematical proofs, outside the scope of the
programs.

\heading{State transitions}
A state consists of the transverse coordinate \(z\) and the offsets
of the selected pieces from Black. For each of the eight nonzero king
steps \(b=(b_x,b_y)\) update \(z\) by \(b_x\) or \(b_x-b_y\) as appropriate.
Discard steps outside the strip. Subtract \(b\) from each present
offset. Against a king discard a step if the resulting offset has
Chebyshev norm at most one. Against knights remove a zero offset and
discard the step if any surviving offset \((r,s)\) has
\(r^2+s^2=5\). A legal capture suffices in the axial two-knight test.

Always include a pass. For a king reply add any king step to its
new offset, retaining separation at least two. For a knight reply add
one of the eight jumps to one surviving knight, excluding coincidence
with Black or another knight. In particular a reply giving check is
included. The tests have no restriction on the distance of a successor
from the origin. The support rules below assign its potential wherever
it lies.

\heading{One-round costs}
With \(s=b_x+b_y\) and the conventions of Section~\ref{sec:cert}, the
costs in \eqref{eq:bellman} are
\[
\begin{array}{ll}
 K,\ \text{north}       &10\pass+10\Del j-3b_y,\\
 K,\ \text{north-east}  &4\pass+2\Del(i+j)-s,\\
 NN,\ \text{north}      &1+4\pass+2\Del Q-2b_y,\\
 NN,\ \text{north-east} &151-143s-50d .
\end{array}
\]
In the last row with zero or one knight restrict the step to east,
north or north-east and take the maximum of the displayed cost and
\(8(4-3s)\). This enforces the two simultaneous bounds. The reduced
test also covers the exterior as proved in Section~\ref{sec:dg}.
For each finite state the checker accepts when a permitted capture
ends the test or a step passes for every reply. A successor of
infinite potential always fails.

\heading{Tables}
The files \code{K/axis.csv} and \code{K/diagonal.csv} give
\((z,i,j,V)\), with 145 and 367 nonzero rows. Omitted values are zero.
The entries of \code{NN\_axis/fast.csv} are
\((z,a_x,a_y,b_x,b_y,V)\), with the offsets in lexicographic order.
Of the 52,054 rows, four encode \(+\infty\) by \(-1\). Omitted
values again vanish.

In \code{NN\_diag/cert15b.txt} the first line holds search parameters.
The remaining rows have the same six fields as the axial pair table.
A zero second offset means a singleton. The 222 singleton entries are
given without symmetry reduction. Expand the 6,826 pair rows under
interchange of knights and simultaneous interchange of both coordinate
axes with \(z\mapsto14-z\). This yields 13,642 unordered pair corrections.
Use zero for absent singleton entries and the maximum of the two
singleton values for a pair without a correction.

\heading{Finding and checking the potentials}
A useful search update, with minimization over legal moves and
maximization over replies, is
\[
 V_{\rm new}(s)=\max\bigl\{0,\ \min_b\max_w
                \bigl(c(s,b,w)+V_{\rm old}(s')\bigr)\bigr\}.
\]
For a permitted terminating capture use value zero for that action.
For the two king tables, starting at zero in radius 7 and extending
by zero outside, synchronous updates first give equality at iterations
9 and 25, respectively. The knight generators use queues of affected
predecessors to find sparse tables. The proof needs only the final
one-round inequalities. It requires no convergence assumption or
claim that a search found optimal potentials.

The direct checks in \code{king\_check.py}, \code{NN\_axis/dense.cpp}
and \code{NN\_diag/verify.cpp} implement the tests above.
For a separate check, \code{solo.py} regenerates the king and
single-knight potentials from absolute moves, and \code{cross.cpp}
first tabulates worst replies at positions after Black moves, then
tests Black's choices. It checks one additional ring in each
two-knight problem. The ancillary README gives the commands and counts.

\section*{Acknowledgements and use of AI}
\small
In the preliminary three-knight experiments, Google's \mbox{Gemini 4 Carbon}
helped write the code and proposed the radius constraint
\(\max_i\|N_i-K\|_\infty\le R\) to reduce the search space. Gemini
interpreted the results as evidence that, on large boards, winning from
certain compact formations would require White to split its forces. This
insight motivated the distinction between local and external pieces in
Section~\ref{sec:run}.

OpenAI's \mbox{GPT-6.2 Astra Ultra} helped develop the proof, search for
counterexamples, write and test the certificate generators and checkers, and
draft the manuscript. The author takes responsibility for the results and
their presentation.

\medskip
\noindent\small\textsc{Department of Mathematics, School of Mathematics Science,
Tiangong University, Binshuixi Road 399, 300190 Tianjin, China}\\[2pt]
\emph{Email address}\quad\href{mailto:limuxi@ustc.edu.cn}{\texttt{limuxi@ustc.edu.cn}}
\end{document}